\documentclass[11pt,a4paper]{article}

\usepackage[T1]{fontenc}
\usepackage[utf8]{inputenc}
\usepackage{lmodern}
\usepackage[margin=2.5cm]{geometry}
\usepackage{graphicx}
\usepackage[round]{natbib}
\usepackage{amsmath,amssymb,amsfonts}
\usepackage[colorlinks=true,allcolors=blue]{hyperref}

\newtheorem{remark}{Remark}

\newtheorem{proposition}{Proposition}
\newtheorem{theorem}{Theorem}
\newtheorem{corollary}{Corollary}
\newtheorem{assumption}{Assumption}

\newenvironment{pf}{\par\noindent\textbf{Proof.}\ }{\par\medskip}  
\newcommand{\qed}{\hfill$\square$}                                  
\newenvironment{keyword}{\par\medskip\noindent\textbf{Keywords:}\ }{\par}

\title{Descriptor realization and reduction of LTI systems\\ from a single input--output trajectory}
\author{Pauline Kergus\\[4pt]
\small LAPLACE, CNRS, INP Toulouse, Université de Toulouse, France\\
\small\texttt{pauline.kergus@cnrs.fr}}
\date{}

\begin{document}
\maketitle

\begin{abstract}
The Hankel and Loewner frameworks build descriptor realizations and reduced-order models from Markov parameters or frequency response samples, whose estimation from measured signals blurs the system order. This paper builds a matrix pencil by projecting the output data of a single trajectory onto its input data. Despite the bias due to initial conditions, the pencil admits an observability--reachability factorization: the order and poles are recovered exactly from noise-free data. The bias only affects the zeros, decays exponentially with the pencil size, and can be removed by least squares. The estimates are consistent under output noise uncorrelated with the input.

\begin{keyword}
Linear system identification, Subspace methods, Realization theory, Model reduction, Matrix pencils.
\end{keyword}
\end{abstract}
\section{Introduction}
Matrix pencil approaches occupy a particular place among data-driven modelling techniques. In the Hankel framework, rooted in the Ho--Kalman and Kung realization algorithms \citep{ho1966,Kung1978,schutter2000minimal}, and in the Loewner framework \citep{mayo2007}, based on Lagrangian interpolation of frequency-domain data, a descriptor realization of the underlying system is written directly in terms of data matrices, without solving any optimization problem. The key structural property shared by both frameworks is that the involved pencils factor as an observability-like matrix times a reachability-like matrix. As a consequence, a rank-revealing decomposition of the pencil exposes the order of the underlying system, and reduced-order models are obtained by a Petrov--Galerkin projection. In these frameworks, model order selection is therefore structural rather than tuned a priori.

These frameworks, however, are limited in practice as they are based on non-parametric representations of the underlying system: Markov parameters for the Hankel framework, samples of the transfer function for the Loewner framework. Such data are rarely measured directly, and in most identification problems they must be estimated from input--output time-domain records, e.g. by least-squares estimation of a finite impulse response or by spectral analysis. This introduces estimation error, and both frameworks are known to be sensitive to pertubed data \citet{kergus2022}. 


On the other hand, subspace identification methods, such as N4SID and MOESP \citep{vanoverschee1994,verhaegen1992}, work directly with block Hankel matrices of input--output data, from a single trajectory, and are consistent in the presence of noise. They rely on a one-sided description of the data: the observability matrix, and/or a state sequence, is estimated from a projection of the data matrices, and the system matrices are then obtained by least squares. The order is read from the singular values of this projection, but the reachability side of the data is not used to build the model.

This paper bridges these two lines of work by building a matrix pencil approach directly from a single input--output trajectory. The proposed pencil admits an exact observability--reachability factorization, which enables to recover the order of the underlying system and to build a descriptor realization through Petrov--Galerkin projection. This matrix pencil arise naturally when writing matrix input-output equations from the impulse response representation of the system, similarly to what has been done in subspace identification \cite{vanoverschee1994} based on a state-space representation of the system. However, as the considered data is finite in practice, initial conditions introduce a bias on the pencil that can be handled in the proposed approach. Finally, compared to traditional pencil approaches, the one proposed in this paper is consistent in the presence of additive output noise uncorrelated with the input.

The paper is organized as follows. Section~\ref{sec:prelim} states the problem and recalls the Hankel and Loewner frameworks as Petrov--Galerkin projections. The proposed pencil is introduced in Section~\ref{sec:descriptor}, where its behaviour with finite and noisy data is analysed and compared to existing methods. Numerical examples are given in Section~\ref{sec:num}, where the approach is compared to N4SID and to the Hankel and Loewner frameworks, and conclusions are drawn in Section~\ref{sec:conclu}.
 

\section{Preliminaries}\label{sec:prelim}

\subsection{Problem setting and notation}
Consider a discrete-time, controllable and observable LTI system of order $n$:
\begin{equation}
\mathbf{x}_{k+1} = \mathbf{A}\mathbf{x}_k + \mathbf{B}u_k, \qquad \mathbf{y}_k = \mathbf{C}\mathbf{x}_k + \mathbf{D}\mathbf{u}_k,
\label{eq:sys}
\end{equation}
with $\mathbf{x} \in \mathbb{R}^{n}$ the state vector, $\mathbf{u} \in \mathbb{R}^{m}$ the input vector, $\mathbf{y} \in \mathbb{R}^{p}$ the output vector, 
$\mathbf{A} \in \mathbb{R}^{n \times n}$, $\mathbf{B} \in \mathbb{R}^{n \times m}$, $\mathbf{C} \in \mathbb{R}^{p \times n}$ and $\mathbf{D}\in \mathbb{R}^{p \times m}$. 

Its transfer function is given by:
\begin{equation}\label{eq:tf}
  \mathbf{H}(z) = \mathbf{D} + \mathbf{C}(zI_n - \mathbf{A})^{-1}{B} = \sum_{k=0}^{\infty} \mathbf{h}_k z^{-k},
\end{equation}
where the Markov parameters $\left\{ \mathbf{h}_k \right\}$ are defined as follows:
\begin{equation}
    \mathbf{h}_0= \mathbf{D} ~\textnormal{and} ~ \mathbf{h}_k = \mathbf{C} \mathbf{A}^{k-1}\mathbf{B}, ~ \forall k > 0,
    \label{eq:MarkovParameters}
\end{equation}
and also define the input-output behaviour of the system in time-domain as follows:
\begin{equation}
    \mathbf{y}_{t}=\sum_{k=0}^{\infty} \mathbf{h}_{k} \mathbf{u}_{t-k}.
    \label{eq:IIR_convolution}
\end{equation} 

For $k\geq 1$, the
observability $\mathcal{O}_k$ and controlability $\mathcal{C}_k$ matrices are:
\begin{equation}\label{eq:OC}
  \mathcal{O}_k = \begin{bmatrix} \mathbf{C} \\ \mathbf{CA} \\ \vdots \\ \mathbf{CA}^{k-1}\end{bmatrix},
  \quad
  \mathcal{C}_k = \begin{bmatrix} \mathbf{B} & \mathbf{AB} & \cdots & \mathbf{A}^{k-1}\mathbf{B} \end{bmatrix}.
\end{equation}

\subsection{Model reduction by Petrov--Galerkin projection}
\label{subsec:PG}
The Hankel and Loewner frameworks are based on the Petrov--Galerkin projection, recalled hereafter, which is commonly used in Model Order Reduction (MOR). 

Given two matrices $\mathbf{V},\mathbf{W}\in\mathbb{R}^{n\times r}$ of full column rank, with $r\leq n$, the state is approximated as $\mathbf{x}_k\approx\mathbf{V}\hat{\mathbf{x}}_k$, with
$\hat{\mathbf{x}}_k\in\mathbb{R}^r$, and the residual of the state equation is constrained to be orthogonal to the range of $\mathbf{W}$. This Petrov--Galerkin condition yields the reduced-order model (ROM):
\begin{equation}\label{eq:PG}
  \left\{\begin{array}{r@{\,=\,}l}
    \mathbf{W}^T\mathbf{V}\,\hat{\mathbf{x}}_{k+1} &
    \mathbf{W}^T\mathbf{A}\mathbf{V}\,\hat{\mathbf{x}}_k
    + \mathbf{W}^T\mathbf{B}\,\mathbf{u}_k \\
    \hat{\mathbf{y}}_k & \mathbf{C}\mathbf{V}\,\hat{\mathbf{x}}_k
    + \mathbf{D}\,\mathbf{u}_k
  \end{array}\right. ,
\end{equation}
whose transfer function only depends on the subspaces spanned by the columns of $\mathbf{V}$ and $\mathbf{W}$, and not on the particular bases chosen for these subspaces \citep{antoulas2005approximation}. 

Model-based reduction methods differ in the way these subspaces are chosen, and most of them approximate the reachable and observable subspaces of \eqref{eq:sys}, spanned by the columns of $\mathcal{C}_k$ and $\mathcal{O}_k^T$, or by their frequency-domain counterparts.
\begin{itemize}
  \item \emph{Balanced truncation} \citep{moore1981principal} retains the dominant directions of the reachability and observability Gramians 
  obtained by solving two Lyapunov equations. The associated Hankel singular values provide an a priori bound on the $\mathcal{H}_\infty$ approximation
  error.
  \item \emph{Interpolatory methods} \citep{grimme1997krylov,antoulas2020interpolatory}
  build $\mathbf{V}$ and $\mathbf{W}$ from Krylov subspaces. If
  $\operatorname{im}\mathcal{C}_k\subseteq\operatorname{im}\mathbf{V}$
  and $\operatorname{im}\mathcal{O}_k^T\subseteq\operatorname{im}\mathbf{W}$,
  the ROM \eqref{eq:PG} matches the first $2k$ Markov parameters
  $\mathbf{h}_1,\dots,\mathbf{h}_{2k}$. If
  $(\lambda\mathbf{I}_n-\mathbf{A})^{-1}\mathbf{B}\in\operatorname{im}\mathbf{V}$
  and
  $(\mu\mathbf{I}_n-\mathbf{A})^{-T}\mathbf{C}^T\in\operatorname{im}\mathbf{W}$,
  the ROM interpolates $\mathbf{H}$ at $\lambda$ and $\mu$.
\end{itemize}
These two model-based families of MOR techniques require access to the state-space matrices of the full-order model \eqref{eq:sys}. They therfore involve computations whose
cost grows with $n$: balanced truncation require dense Lyapunov solvers, while Krylov methods require repeated solutions of large systems. This becomes prohibitive for
very large-scale models, e.g.\ from finite element discretizations
\cite{benner2015survey}. Data-driven matrix pencil frameworks avoid both
limitations: as recalled below, they build the reduced-order model
from data only, through a decomposition whose size is set by the
amount of data rather than by $n$. As shown in the next subsections,
they can actually be interpreted as Petrov--Galerkin projections
\eqref{eq:PG} whose bases are implicitly contained in the data.

%
%
%

\subsection{The Hankel framework}\label{subsec:HF}

The Hankel framework \cite{schutter2000minimal} builds a realization
from the impulse response, similarly to the Ho--Kalman algorithm
\cite{ho1966} or Silverman realization \cite{Silv71}. Given the Markov
parameters $\{\mathbf{h}_k\}_{k=0}^{2K}$, the Hankel pencil
$(\mathcal{H},\mathcal{H}_s)$, with
$\mathcal{H},\mathcal{H}_s\in\mathbb{R}^{Kp\times Km}$, is defined
block-wise, for $i,j = 1,\dots,K$, by
\begin{equation}\label{eq:Hankel_pencil}
  \mathcal{H}_{(i,j)} = \mathbf{h}_{i+j-1}, \qquad
  \mathcal{H}_{s(i,j)} = \mathbf{h}_{i+j},
\end{equation}
and its first block column and first block row are denoted
\begin{equation}\label{eq:Hankel_BC}
  \mathcal{H}_{c} = \begin{bmatrix} \mathbf{h}_1 \\ \vdots \\ \mathbf{h}_K \end{bmatrix},
  \qquad
  \mathcal{H}_{r} = \begin{bmatrix} \mathbf{h}_1 & \cdots & \mathbf{h}_K \end{bmatrix}.
\end{equation}
From \eqref{eq:MarkovParameters} and \eqref{eq:OC}, these data
matrices factor as
\begin{equation}\label{eq:hankelfact}
  \begin{aligned}
  \mathcal{H} &= \mathcal{O}_K\mathcal{C}_K, &
  \mathcal{H}_s &= \mathcal{O}_K\mathbf{A}\,\mathcal{C}_K, \\
  \mathcal{H}_c &= \mathcal{O}_K\mathbf{B}, &
  \mathcal{H}_r &= \mathbf{C}\,\mathcal{C}_K .
  \end{aligned}
\end{equation}
Consider then the descriptor model
\begin{equation}\label{eq:dss_Hankel}
  \left\{\begin{array}{r@{\,=\,}l}
    \mathcal{H}\,\hat{\mathbf{x}}_{k+1} &
    \mathcal{H}_s\,\hat{\mathbf{x}}_k + \mathcal{H}_c\,\mathbf{u}_k \\
    \hat{\mathbf{y}}_k & \mathcal{H}_r\,\hat{\mathbf{x}}_k
    + \mathbf{h}_0\,\mathbf{u}_k
  \end{array}\right. .
\end{equation}
Comparing \eqref{eq:hankelfact} with \eqref{eq:PG} shows that
\eqref{eq:dss_Hankel} is exactly the Petrov--Galerkin projection of
\eqref{eq:sys} with $\mathbf{V} = \mathcal{C}_K$ and
$\mathbf{W} = \mathcal{O}_K^T$. Compared to model-based MOR techniques based on projection, these bases are never computed as the projected matrices are directly available from the data. However, for $K\geq n$, \eqref{eq:dss_Hankel} is a redundant, non-minimal model realization of \eqref{eq:sys} that must be compressed.

This compression is obtained through a singular value decomposition of the Hankel matrix,
\begin{equation}\label{eq:svd_hankel}
  \mathcal{H} = X\Sigma Y^T \approx X_r\Sigma_r Y_r^T,
\end{equation}
where $X_r$ and $Y_r$ gather the first $r$ left and right singular
vectors. Projecting \eqref{eq:dss_Hankel} onto these basis yields
\begin{equation}\label{eq:dss_Hankel_reduced}
  \left\{\begin{array}{r@{\,=\,}l}
    X_r^T\mathcal{H}Y_r\,\tilde{\mathbf{x}}_{k+1} &
    X_r^T\mathcal{H}_sY_r\,\tilde{\mathbf{x}}_k
    + X_r^T\mathcal{H}_c\,\mathbf{u}_k \\
    \tilde{\mathbf{y}}_k & \mathcal{H}_rY_r\,\tilde{\mathbf{x}}_k
    + \mathbf{h}_0\,\mathbf{u}_k
  \end{array}\right. ,
\end{equation}
which, by \eqref{eq:hankelfact}, is the Petrov--Galerkin projection
\eqref{eq:PG} of \eqref{eq:sys} with $\mathbf{V} = \mathcal{C}_KY_r$
and $\mathbf{W} = \mathcal{O}_K^TX_r$. The SVD selects the $r$
dominant directions within the observability and controllability subspaces. Since $\mathcal{O}_K$ and $\mathcal{C}_K$ have rank $n$ for $K\geq n$, $\mathcal{H}$ has
exactly $n$ nonzero singular values, which reveals the order of the
system. For $r=n$, \eqref{eq:dss_Hankel_reduced}
is a minimal realization of \eqref{eq:sys}. For $r<n$, it is a
reduced-order model. As $K\to\infty$, \eqref{eq:dss_Hankel_reduced} tends to the balanced truncation of \eqref{eq:sys} up to a change of state coordinates \cite{Kung1978}.

\subsection{The Loewner framework}
\label{subsec:LF}
The Loewner framework \cite{mayo2007} interpolates frequency-domain data $\left\{\mathbf{H}(z_k)\right\}_{k=1}^{2K}$. The data is partitioned into two disjoint subsets, $\left\{\mathbf{H}(\mu_i)\right\}_{i=1}^K$ and $\left\{\mathbf{H}(\lambda_j)\right\}_{j=1}^K$. The Loewner pencil $(\mathbb{L},\mathbb{L}_s)$ is defined block-wise by
\begin{equation}\label{eq:Loewner_pencil}
    \mathbb{L}_{(i,j)} = \frac{\mathbf{H}(\mu_i)-\mathbf{H}(\lambda_j)}{\mu_i-\lambda_j} \qquad
    \mathbb{L}_{s_{(i,j)}} = \frac{\mu_i\mathbf{H}(\mu_i)-\lambda_j\mathbf{H}(\lambda_j)}{\mu_i-\lambda_j}.
\end{equation}
The Loewner pencil $\left(\mathbb{L},\mathbb{L}_s\right)$ can be factored:
\begin{equation}
\mathbb{L}=-\mathcal{O}_{ext}\mathcal{R}_{ext}, \qquad \mathbb{L}_s=-\mathcal{O}_{ext}A\mathcal{R}_{ext},
\label{eq:loewnerfact}
\end{equation}
with extended observability $\mathcal{O}_{ext}$ and extended reachability $\mathcal{R}_{ext}$ matrices defined by block rows and block columns respectively:
$$\mathcal{O}_{ext,i}=\mathbf{C}(\mu_i\mathbf{I}_n-\mathbf{A})^{-1} \qquad \mathcal{R}_{ext}=(\lambda_j\mathbf{I}_n-\mathbf{A})^{-1}\mathbf{B}>.$$
With the samples $\mathbf{H}(\mu_i)$ stacked as input matrix and $\mathbf{H}(\lambda_j)$ as output matrix, the resulting descriptor model is the Petrov--Galerkin projection \eqref{eq:PG} of \eqref{eq:sys} with $\mathbf{V}=\mathcal{R}_{ext}$ and
$\mathbf{W}=\mathcal{O}_{ext}^T$. The Loewner framework is the data-driven counterpart of interpolatory projection methods \citep{antoulas2020interpolatory}. As for the Hankel framework, the rank of the pencil reveals the order for $K\geq n$, and compression as in \eqref{eq:svd_hankel}--\eqref{eq:dss_Hankel_reduced}
yields minimal realizations or reduced-order models.

\subsection{Problem statement}

In both the Hankel and Loewner frameworks, the pencil is built from non-parametric representations of the system, Markov parameters $\{\mathbf{h}_k\}$ or frequency response samples $\{\mathbf{H}(z_k)\}$. The problem considered in this work is to propose a similar realization framework when only a trajectory
$\{\mathbf{u}_k, \mathbf{y}_k\}_{k=0}^{2K-1}$ is available, without intermediate estimation of Markov parameters or frequency response.

In this work, a single trajectory $\{\mathbf{u}_k, \mathbf{y}_k\}_{k=0}^{2K-1}$ of \eqref{eq:sys} is considered. Similarly to subspace identification \cite{vanoverschee1994} and its non-parametric counterpart known as Willem's lemma (\cite{willems2005}), the proposed approach is based on Hankel matrices built with the input-ouput data: 
for a signal $\mathbf{w}_k\in\mathbb{R}^q$ and integers
$s\leq t$, the block Hankel matrix with $j$ columns is
\begin{equation}\label{eq:hankeldata}
  W_{s|t} =
  \begin{bmatrix}
    \mathbf{w}_s     & \mathbf{w}_{s+1} & \cdots & \mathbf{w}_{s+j-1} \\
    \mathbf{w}_{s+1} & \mathbf{w}_{s+2} & \cdots & \mathbf{w}_{s+j}   \\
    \vdots  & \vdots  &        & \vdots    \\
    \mathbf{w}_t     & \mathbf{w}_{t+1} & \cdots & \mathbf{w}_{t+j-1}
  \end{bmatrix}\in\mathbb{R}^{(t-s+1)q\times j}.
\end{equation}
$U_{s|t}$ and $Y_{s|t}$ are built from the available input and output data in that way. The input is said to be persistently exciting of order $L$ if
$U_{0|L-1}$ has full row rank, \cite{willems2005}.

\section{A Descriptor Realization from input-output time-domain Data}
\label{sec:descriptor}

\subsection{Matrix input--output equations and proposed pencil}
\label{subsec:main}
First, it is assumed that the considered dataset is noise free (this assumption is lifted in the paragraph \ref{subsec:noise}). Matrix input-output equations are written based on the impulse response model \eqref{eq:IIR_convolution} of the system:
\begin{equation}
    Y_{i|2i-1} = \mathcal{O}_i\Delta_i U_{0|i-1}+\Gamma_i U_{i|2i-1}
    \label{eq:IOequation}
\end{equation}
\begin{equation}
    Y_{i+1|2i-1} = \mathcal{O}_i\mathbf{A}\Delta_i U_{0|i-1}+\Gamma_i^s U_{i|2i-1}
    \label{eq:IOequation_shifted}
\end{equation}
where $\Delta_i = \begin{bmatrix}\mathbf{A}^{i-1}\mathbf{B} & \cdots & \mathbf{A}\mathbf{B} & \mathbf{B}\end{bmatrix}$
denotes the reversed reachability matrix, and $\Gamma_{i+1}\in\mathbb{R}^{(i+1)p\times(i+1)m}$ is the block lower triangular Toeplitz matrix:
\begin{equation}
    \Gamma_i = \begin{bmatrix}
    \mathbf{D} & 0 & 0 & \cdots & 0 \\
    \mathbf{CB} & \mathbf{D} & 0 & \cdots & 0 \\
    \mathbf{CAB} & \mathbf{CB} & \mathbf{D} & \cdots & 0 \\
    \vdots & \vdots & \vdots & \ddots & \vdots \\
    \mathbf{CA^{i-2}B} & \mathbf{CA^{i-3}B} & \mathbf{CA^{i-4}B} & \cdots & \mathbf{D} \\
    \end{bmatrix}
    \label{eq:toeplitz_matrix}.
\end{equation}
Equations \eqref{eq:IOequation} and \eqref{eq:IOequation_shifted} are valid when $i\rightarrow\infty$. This assumption is lifted in paragraph \ref{subsec:finite} to handle the practical case where the dataset length is finite, i.e. when $K$ is finite.

\begin{proposition}\label{prop:ideal}
Assuming that the data $\{\mathbf{u}_k, \mathbf{y}_k\}_{k=0}^{2K-1}$ is noise-free and $i\rightarrow\infty$, if $U_{0|2i}$ has full row rank,
the data matrix $\mathcal{P} = Y_{i|2i}U_{0|2i}^{\dagger}$ satisfies
$\mathcal{P} = \begin{bmatrix}\mathcal{O}_{i+1}\Delta_i & \Gamma_{i+1}\end{bmatrix}$, and a non-minimal realization of the data is given by 
\begin{equation}\label{eq:dss_P}
  \left\{\begin{array}{r@{\,=\,}l}
    \mathcal{P}_E\,\tilde{\mathbf{x}}_{k+1} &
    \mathcal{P}_A\,\tilde{\mathbf{x}}_k
    +\mathcal{P}_B\,\mathbf{u}_k \\
    \tilde{\mathbf{y}}_k & \mathcal{P}_C\,\tilde{\mathbf{x}}_k
    + \mathcal{P}_D\,\mathbf{u}_k
  \end{array}\right. .
\end{equation}
with
\begin{equation}\label{eq:Pblocks}
  \begin{aligned}
  \mathcal{P}_E &:= \mathcal{P}_{[1:i],[1:i]} = \mathcal{O}_i\Delta_i, &
  \mathcal{P}_A &:= \mathcal{P}_{[2:i+1],[1:i]} = \mathcal{O}_i\mathbf{A}\Delta_i, \\
  \mathcal{P}_B &:= \mathcal{P}_{[1:i],[i]} = \mathcal{O}_i\mathbf{B}, &
  \mathcal{P}_C &:= \mathcal{P}_{[1],[1:i]} = \mathbf{C}\Delta_i,
  \end{aligned}
\end{equation}
and $\mathcal{P}_D := \mathcal{P}_{[1],[i+1]} = \mathbf{D}$.
\end{proposition}

\begin{pf}
Under the considered assumption, \eqref{eq:IOequation} and \eqref{eq:IOequation_shifted} read
$Y_{i|2i} = \begin{bmatrix}\mathcal{O}_{i+1}\Delta_i & \Gamma_{i+1}\end{bmatrix}U_{0|2i}$,
and $U_{0|2i}U_{0|2i}^{\dagger} = \mathbf{I}$.
The non-minimal realization \eqref{eq:dss_P} is then obtained through Petrov--Galerkin projection \eqref{eq:PG} with $\mathbf{V}=\Delta_i$ and $\mathbf{W}^T=\mathcal{O}_i$.
\qed
\end{pf}

As in the Hankel framework (Section~\ref{subsec:HF}), the descriptor model \eqref{eq:dss_P} is redundant for $i\geq n$, and a minimal realization ($r=n$) or a ROM ($r<n$) can be obtained by compressing it onto the $n$ dominant singular directions of $\mathcal{P}_E$:
\begin{equation}\label{eq:svd_P_E}
  \mathcal{P}_E = X\Sigma Y^T \approx X_r\Sigma_r Y_r^T,
\end{equation}
and the resulting model becomes:
\begin{equation}\label{eq:dss_P_reduced}
  \left\{\begin{array}{r@{\,=\,}l}
    X_r^T\mathcal{P}_E Y_r\,\tilde{\mathbf{x}}_{k+1} &
    X_r^T\mathcal{P}_A Y_r\,\tilde{\mathbf{x}}_k
    +X_r^T\mathcal{P}_B\,\mathbf{u}_k \\
    \tilde{\mathbf{y}}_k & \mathcal{P}_C Y_r\,\tilde{\mathbf{x}}_k
    + \mathcal{P}_D\,\mathbf{u}_k
  \end{array}\right. .
\end{equation}

\subsection{Handling finite data and initial conditions bias}\label{subsec:finite}
In practice, the dataset is finite and starts from an unknown initial state $\mathbf{x}_0$. The input--output behaviour is then exactly described by:
\begin{equation}\label{eq:FIR_convolution}
  \mathbf{y}_{t} = \mathbf{C}\mathbf{A}^t\mathbf{x}_0
  + \sum_{k=0}^{t}\mathbf{h}_k\mathbf{u}_{t-k}.
\end{equation}
The input-output matrix equations then write:
\begin{equation}\label{eq:IOequation_x0}
  Y_{i|2i} = \mathcal{O}_{i+1}\Delta_i\,U_{0|i-1} + \Gamma_{i+1}\,U_{i|2i}
  + \mathcal{O}_{i+1}\mathbf{A}^i\mathbf{X}_0,
\end{equation}
with $\mathbf{X}_0 = \begin{bmatrix}\mathbf{x}_0 & \mathbf{x}_1 & \cdots & \mathbf{x}_{j-1}\end{bmatrix}$ containing the state trajectory starting from the initial state $\mathbf{x}_0$. 

As highlighted by \eqref{eq:IOequation_x0}, initial conditions introduce a bias in the estimation proposed in Proposition~\ref{prop:ideal}. More specifically, denoting $\mathcal{P} = \begin{bmatrix}\mathcal{O}_{i+1}\Delta_i & \Gamma_{i+1}\end{bmatrix}$
the ideal data matrix of Proposition~\ref{prop:ideal}, the projection matrix computed from the data is now:
\begin{equation}\label{eq:biased_projection}
  \tilde{\mathcal{P}} = Y_{i|2i}U_{0|2i}^{\dagger}
  = \mathcal{P}+\mathcal{O}_{i+1}\mathbf{A}^i\mathbf{X}_0U_{0|2i}^{\dagger}.
\end{equation}

In what follows, $U_{0|2i}^{\dagger}$ is partitioned as
$U_{0|2i}^{\dagger} = \begin{bmatrix}\Pi_p & \Pi_f\end{bmatrix}$,
where $\Pi_p$ is made of its first $im$ columns. Similarly to the ideal case \eqref{eq:Pblocks}, matrices are extracted from the biased projection $\tilde{\mathcal{P}}$ and, based on \eqref{eq:IOequation_x0}, they satisfy: 
\begin{equation}\label{eq:Pblocks_finite}
  \begin{aligned}
  \tilde{\mathcal{P}}_E & = \tilde{\mathcal{P}}_{[1:i],[1:i]} = \mathcal{O}_i\tilde{\mathcal{R}}_i \\
  \tilde{\mathcal{P}}_A & = \tilde{\mathcal{P}}_{[2:i+1],[1:i]} = \mathcal{O}_i\mathbf{A}\tilde{\mathcal{R}}_i \\
  \tilde{\mathcal{P}}_C & = \tilde{\mathcal{P}}_{[1],[1:i]} = \mathbf{C}\tilde{\mathcal{R}}_i\\
  \tilde{\mathcal{P}}_B & = \tilde{\mathcal{P}}_{[1:i],[i]} = \mathcal{O}_i\tilde{\mathbf{B}} = \mathcal{O}_i(\mathbf{B}+\mathbf{A}^i\mathbf{X}_0\Pi_p^{(i)}) \\
  \tilde{\mathcal{P}}_D & = \tilde{\mathcal{P}}_{[1],[i+1]} = \tilde{\mathbf{D}} = \mathbf{D}+\mathbf{C}\mathbf{A}^i\mathbf{X}_0\Pi_f^{(1)}
  \end{aligned}
\end{equation}
with $\tilde{\mathcal{R}}_i = \Delta_i + \mathbf{A}^i\mathbf{X}_0\Pi_p$, $\Pi_p^{(i)}$ the last block column of $\Pi_p$ and $\Pi_f^{(1)}$ the first block column of $\Pi_f$.

The following result shows that, despite the bias introduced by initial conditions, the order of the system is still given by the rank of $\tilde{\mathcal{P}}_E$ as in the ideal case, and the poles of the underlying system are the ones of the pencil $(\tilde{\mathcal{P}}_A,\tilde{\mathcal{P}}_E)$. 

\medskip
\begin{theorem}\label{thm:finite}
Let $U_{0|2i}$ have full row rank. If, $\mathcal{O}_i$ has full column rank and $\tilde{\mathcal{R}}_i$ has full row rank, then:

(i) $\tilde{\mathcal{P}}_E$ has rank $n$;

(ii) $\lambda\in\mathbb{C}$ is an eigenvalue of $\mathbf{A}$ if   and only if there exists $\mathbf{v}$ such that $\tilde{\mathcal{P}}_E\mathbf{v}\neq 0$ and $\tilde{\mathcal{P}}_A\mathbf{v} = \lambda\tilde{\mathcal{P}}_E\mathbf{v}$.
\end{theorem}

\begin{pf}
(i) The first result follows immediately from the assumptions, which are discussed in Remark \ref{rmq:rank}. From \eqref{eq:Pblocks_finite} and assuming $\mathcal{O}_i$ full column rank and $\tilde{\mathcal{R}}_i$ full row rank, then $\tilde{\mathcal{P}}_E=\mathcal{O}_i\tilde{\mathcal{R}}_i$ is the product of an $ip\times n$ matrix of rank $n$ and of an $n\times im$ matrix of rank $n$, and therefore of rank $n$.

(ii) Let $\mathbf{v}$ be such that $\tilde{\mathcal{P}}_E\mathbf{v}\neq 0$
and $\tilde{\mathcal{P}}_A\mathbf{v} = \lambda\tilde{\mathcal{P}}_E\mathbf{v}$, then from \eqref{eq:Pblocks_finite}:
$$\mathcal{O}_i\mathbf{A}\tilde{\mathcal{R}}_i\mathbf{v}=\lambda \mathcal{O}_i\tilde{\mathcal{R}}_i\mathbf{v}$$
and since $\mathcal{O}_i$ has full
column rank, $\lambda$ is an eigenvalue of $\mathbf{A}$ with eigenvector $\mathbf{w} = \tilde{\mathcal{R}}_i\mathbf{v}$, which is nonzero
since $\mathcal{O}_i\mathbf{w}\neq 0$. 

Conversely, if $\mathbf{A}\mathbf{w}=\lambda\mathbf{w}$
with $\mathbf{w}\neq 0$, there exists $\mathbf{v}$ such that
$\tilde{\mathcal{R}}_i\mathbf{v}=\mathbf{w}$, since
$\tilde{\mathcal{R}}_i$ has full row rank. Then
$\tilde{\mathcal{P}}_E\mathbf{v} = \mathcal{O}_i\mathbf{w}\neq 0$ and
$\tilde{\mathcal{P}}_A\mathbf{v} = \mathcal{O}_i\mathbf{A}\mathbf{w}
= \lambda\tilde{\mathcal{P}}_E\mathbf{v}$. \qed
\end{pf}

\medskip
\begin{remark}[Rank assumptions]\label{rmq:rank}
Since $(\mathbf{A},\mathbf{C})$ is observable and $(\mathbf{A},\mathbf{B})$ controllable, $\mathcal{O}_i$ (and $\Delta_i$) have full column (and row) rank equal to $n$ for $i\geq n$. In Corollary \ref{cor:rank}, it is shown that the full row rank condition on the matrix $\tilde{\mathcal{R}}_i$ is satisfied for $i$ large enough for asymptotically stable systems.
\end{remark}

Following \eqref{eq:Pblocks_finite}, the bias only affects the input and feedthrough matrices of the resulting model, i.e. the zeros of the model. Indeed, the resulting model obtained from $\tilde{\mathcal{P}}$ is the Petrov--Galerkin projection \eqref{eq:PG} of the system $(\mathbf{A},\tilde{\mathbf{B}},\mathbf{C},\tilde{\mathbf{D}})$ with $\mathbf{V}=\tilde{\mathcal{R}}_i$ and $\mathbf{W}^T=\mathcal{O}_i$, instead of being a projection of the true system \eqref{eq:sys}. In what follows, Proposition \ref{prop:rate} shows that the bias decays exponentially with $i$, at the rate of the
slowest pole of the system when it is asymptotically stable. Then \eqref{eq:LS} shows how the bias can be removed on the input and feedthrough matrices through a least-square formulation.

\medskip
\begin{proposition}\label{prop:rate}
Let $\mathbf{A}$ be Schur stable, i.e. $\rho(\mathbf{A})<1$, and let
$\bar{x} = \|\mathbf{X}_0\|_F/\sqrt{j}$ be the root-mean-square norm
of $\mathbf{X}_0 = \begin{bmatrix}\mathbf{x}_0 & \mathbf{x}_1 & \cdots & \mathbf{x}_{j-1}\end{bmatrix}$, and assume that $\sigma_{\min}(U_{0|2i})\geq\mu\sqrt{j}$ for some $\mu>0$. Then, with
$\varepsilon_i = \|\mathbf{A}^i\|_2\,\bar{x}/\mu$,
\begin{align}
  \|\tilde{\mathcal{P}}-\mathcal{P}\|_2 &\leq \|\mathcal{O}_{\infty}\|_2\,\varepsilon_i,
  \label{eq:rate_P}\\
    \|\tilde{\mathcal{R}}_i-\Delta_i\|_2 &\leq \varepsilon_i,
  \label{eq:rate_R}\\
  \|\tilde{\mathbf{B}}-\mathbf{B}\|_2 &\leq \varepsilon_i,
  \label{eq:rate_B}\\
  \|\tilde{\mathbf{D}}-\mathbf{D}\|_2 &\leq \|\mathbf{C}\|_2 \varepsilon_i. \label{eq:rate_D}
\end{align}
Consequently, the transfer function
$\tilde{\mathbf{H}}(z) = \tilde{\mathbf{D}} + \mathbf{C}(z\mathbf{I}_n-\mathbf{A})^{-1}\tilde{\mathbf{B}}$
of the system $(\mathbf{A},\tilde{\mathbf{B}},\mathbf{C},\tilde{\mathbf{D}})$
satisfies
\begin{equation}\label{eq:rate_H}
  \|\tilde{\mathbf{H}}-\mathbf{H}\|_{\infty}
  \leq \Big(\|\mathbf{C}\|_2 + \sup_{|z|=1}\|\mathbf{C}(z\mathbf{I}_n-\mathbf{A})^{-1}\|_2\Big)\,\varepsilon_i.
\end{equation}
In particular, all these biases decrease exponentially with $i$.
\end{proposition}

\begin{pf}
Since $\|U_{0|2i}^{\dagger}\|_2 = 1/\sigma_{\min}(U_{0|2i})$ and
$\|\mathbf{X}_0\|_2\leq\|\mathbf{X}_0\|_F = \sqrt{j}\,\bar{x}$,
\begin{equation*}
  \|\mathbf{A}^i\mathbf{X}_0U_{0|2i}^{\dagger}\|_2
  \leq \|\mathbf{A}^i\|_2\,\|\mathbf{X}_0\|_2\,\|U_{0|2i}^{\dagger}\|_2
  \leq \varepsilon_i .
\end{equation*}
As $\mathcal{O}_{i+1}$ is a submatrix of $\mathcal{O}_\infty$,
$\|\mathcal{O}_{i+1}\|_2\leq\|\mathcal{O}_{\infty}\|_2$, and \eqref{eq:rate_P} follows from \eqref{eq:biased_projection}. 

Since $\Pi_p$, $\Pi_p^{(i)}$ and $\Pi_f^{(1)}$ are made of columns of
$U_{0|2i}^{\dagger}$, the norms of $\mathbf{A}^i\mathbf{X}_0\Pi_p$,
$\mathbf{A}^i\mathbf{X}_0\Pi_p^{(i)}$ and
$\mathbf{A}^i\mathbf{X}_0\Pi_f^{(1)}$ are also bounded by
$\varepsilon_i$, which gives \eqref{eq:rate_R}, \eqref{eq:rate_B} and \eqref{eq:rate_D} by definition of
$\tilde{\mathcal{R}}_i$, $\tilde{\mathbf{B}}$ and $\tilde{\mathbf{D}}$.

Finally, \eqref{eq:rate_H} follows from
$\tilde{\mathbf{H}}(z)-\mathbf{H}(z) = (\tilde{\mathbf{D}}-\mathbf{D})
+ \mathbf{C}(z\mathbf{I}_n-\mathbf{A})^{-1}(\tilde{\mathbf{B}}-\mathbf{B})$ and the bounds \eqref{eq:rate_B} and \eqref{eq:rate_D}. 

For a Schur stable matrix $\mathbf{A}$ and any
$\rho\in(\rho(\mathbf{A}),1)$, where $\rho(\mathbf{A})$ denotes the spectral radius of $\mathbf{A}$, there exists $\kappa\geq 1$ such that
$\|\mathbf{A}^i\|_2\leq\kappa\rho^i$ for all $i\geq 0$, see \citet[Section~5.6]{horn2013matrix}, so the bias bound $\varepsilon_i$ decays exponentially with $i$.
\qed
\end{pf}

\smallskip
\begin{remark}\label{rmq:min_sv_U}
The assumption $\sigma_{\min}(U_{0|2i})\geq\mu\sqrt{j}$
is verified in practice when the input is persistently exciting: it implies $\sigma_{\min}(U_{0|2i})>0$ so one can choose $\mu=\sigma_{\min}(U_{0|2i})/\sqrt{j}$.
\end{remark}

\smallskip
\begin{corollary}\label{cor:rank}
Under the assumptions of Proposition~\ref{prop:rate}, if $i\geq n$ and $\varepsilon_i<\sigma_n(\Delta_i)$, then $\tilde{\mathcal{R}}_i$ has full row rank, so that the
conclusions of Theorem~\ref{thm:finite} hold.
\end{corollary}

\begin{pf}
Since $\Delta_i$ has $n$ rows and $im\geq n$ columns, its smallest singular value satisfies
$\sigma_n(\Delta_i)^2 = \lambda_{\min}(\Delta_i\Delta_i^T)
= \min_{\|\mathbf{w}\|_2=1}\|\mathbf{w}^T\Delta_i\|_2^2$. Hence, for any $\mathbf{w}\in\mathbb{R}^n$ with $\|\mathbf{w}\|_2=1$, writing
$\mathbf{w}^T\Delta_i = \mathbf{w}^T\tilde{\mathcal{R}}_i
- \mathbf{w}^T(\tilde{\mathcal{R}}_i-\Delta_i)$, the triangle inequality gives $\|\mathbf{w}^T\Delta_i\|_2\leq\|\mathbf{w}^T\tilde{\mathcal{R}}_i\|_2
+ \|\mathbf{w}^T(\tilde{\mathcal{R}}_i-\Delta_i)\|_2$, so that, using \eqref{eq:rate_R},
\begin{equation*}
\begin{aligned}
  \|\mathbf{w}^T\tilde{\mathcal{R}}_i\|_2
  &\geq \|\mathbf{w}^T\Delta_i\|_2 - \|\mathbf{w}^T(\tilde{\mathcal{R}}_i-\Delta_i)\|_2\\
  &\geq \sigma_n(\Delta_i) - \varepsilon_i > 0 .
\end{aligned}
\end{equation*}
No nonzero combination of the rows of $\tilde{\mathcal{R}}_i$ is thus
equal to zero, i.e.\ $\tilde{\mathcal{R}}_i$ has full row rank. \qed
\end{pf}

\smallskip
\begin{remark}[Choice of $i$]\label{rmq:i_choice}
For an asymptotically stable system, Proposition~\ref{prop:rate} shows that choosing $i$ large enough is sufficient in practice to make the bias negligible: since $\varepsilon_i\leq\kappa\rho^i\bar{x}/\mu$, a
bias of magnitude $\epsilon$ is reached for
$i\approx\ln\epsilon/\ln\rho(\mathbf{A})$. By
Corollary~\ref{cor:rank}, a large enough $i$, i.e.\ a small enough $\varepsilon_i$, also guarantees that the assumptions of Theorem~\ref{thm:finite} are satisfied. However, $i$ is limited by the length of the trajectory. With $2K$ samples, the data matrices have at most $j=2(K-i)$ columns, and the persistency of excitation of order $2i+1$ requires $j\geq(2i+1)m$. Combined with $i\geq n$, this gives $n\leq i\leq(2K-m)/(2m+2)$, and the trajectory must therefore contain at least $2n(1+m)+m$ samples to recover the order and the poles of the system in the noise-free case. Longer trajectories are needed when the slowest pole is close to the unit circle to let the bias fade, unless the bias is removed as described below.
\end{remark}

When the system is not asymptotically stable, or if $i$ cannot be picked large enough, the bias can be removed exactly as described below, similarly to subspace identification \citep{verhaegen2007filtering}. The idea is to keep the pair $(\mathbf{A},\mathbf{C})$, which is not affected by the bias, and to re-estimate $\mathbf{B}$ and $\mathbf{D}$ by linear least squares. Equation \eqref{eq:FIR_convolution} reads, for $k=0,\dots,2K-1$,
\begin{equation}\label{eq:LS}
  \mathbf{y}_k = \mathcal{P}_C\mathcal{P}_A^k\boldsymbol{\xi}_0
  + \sum_{l=0}^{k-1}\mathcal{P}_C\mathcal{P}_A^{k-1-l}\hat{\mathbf{B}}\mathbf{u}_l
  + \hat{\mathbf{D}}\mathbf{u}_k ,
\end{equation}
with $\boldsymbol{\xi}_0$ the initial state of the model to reproduce the dataset. Equation \eqref{eq:LS} is linear in the unknowns $\theta = \begin{bmatrix}\boldsymbol{\xi}_0^T & \mathrm{vec}(\hat{\mathbf{B}})^T & \mathrm{vec}(\hat{\mathbf{D}})^T\end{bmatrix}^T$, allowing to write the bias removal as a least-square proble $\mathbf{y}=\Phi \theta$, with $\mathbf{y} = \begin{bmatrix}\mathbf{y}_0^T & \cdots & \mathbf{y}_{N-1}^T\end{bmatrix}^T$ and $\Phi$ defined with the following row blocks:
\begin{equation}\label{eq:regressor}
  \Phi_k = \Big[\hat{\mathbf{C}}\hat{\mathbf{A}}^k \ \
  \textstyle\sum_{l=0}^{k-1}\mathbf{u}_l^T\otimes\hat{\mathbf{C}}\hat{\mathbf{A}}^{k-1-l} \ \
  \mathbf{u}_k^T\otimes\mathbf{I}_p\Big].
\end{equation}

\subsection{Consistency with noisy data} \label{subsec:noise}
Consider now that the measured outputs are corrupted by an additive noise, $\tilde{\mathbf{y}}_k = \mathbf{y}_k + \mathbf{v}_k$, where
$\mathbf{y}_k$ is the noise-free output considered so far, and let $V_{i|2i}$ denote the block Hankel matrix \eqref{eq:hankeldata} built from $\mathbf{v}_k$. The projection matrix $\tilde{\mathcal{P}}^{v}$ computed from the noisy outputs is:
\begin{equation}\label{eq:noisy_projection}
  \tilde{\mathcal{P}}^{v} = \tilde{\mathcal{P}} + V_{i|2i}U_{0|2i}^{\dagger},
\end{equation}
where $\tilde{\mathcal{P}}$ is the noise-free data matrix \eqref{eq:biased_projection} of Section~\ref{subsec:finite}. Based on \eqref{eq:noisy_projection}, the noise term vanishes as soon as the noise is uncorrelated with the input and for $j\to\infty$, as in subspace identification methods. This is formalized in the standard Assumptions \eqref{ass:noise} and in Proposition \ref{prop:consistency}.

\begin{assumption}[(\cite{ljung1999system})]\label{ass:noise}
(i) The input $\mathbf{u}$ is quasi-stationary and
$\bar{U} = \lim_{j\to\infty}\frac{1}{j}U_{0|2i}U_{0|2i}^T$ is positive
definite; (ii) the noise $\mathbf{v}$ is zero-mean, quasi-stationary, and uncorrelated with $\mathbf{u}$, so that $\lim_{j\to\infty}\frac{1}{j}V_{i|2i}U_{0|2i}^T = 0$. 
\end{assumption}

\begin{proposition}\label{prop:consistency}
Under Assumption~\ref{ass:noise}, for any fixed $i$,
$\|\tilde{\mathcal{P}}^{v}-\tilde{\mathcal{P}}\|_2\to 0$ as the number of samples tends to infinity. If, in
addition, $\mathbf{A}$ is asymptotically stable, then
\begin{equation}\label{eq:consistency}
  \limsup_{j\to\infty}\|\tilde{\mathcal{P}}^{v}-\mathcal{P}\|_2
  \leq \|\mathcal{O}_\infty\|_2\,\|\mathbf{A}^i\|_2\,\frac{\bar{x}_\infty}{\mu_\infty},
\end{equation}
where $\mu_\infty^2 = \lambda_{\min}(\bar{U})$ and $\bar{x}_\infty$ is
the limit of $\bar{x}$.
\end{proposition}

\begin{pf}
Following \eqref{eq:noisy_projection}:
$$\begin{aligned}
  \tilde{\mathcal{P}}^{v}-\tilde{\mathcal{P}} & = V_{i|2i}U_{0|2i}^{\dagger}\\
  & = \big(\tfrac{1}{j}V_{i|2i}U_{0|2i}^T\big)\big(\tfrac{1}{j}U_{0|2i}U_{0|2i}^T\big)^{-1}
\end{aligned}$$

Under Assumption~\ref{ass:noise}, the first factor tends to zero and the second one to $\bar{U}^{-1}$, which proves the first claim. 

Then, \eqref{eq:consistency} follows from the triangle inequality
$$\|\tilde{\mathcal{P}}^{v}-\mathcal{P}\|_2\leq
\|\tilde{\mathcal{P}}^{v}-\tilde{\mathcal{P}}\|_2
+\|\tilde{\mathcal{P}}-\mathcal{P}\|_2$$
and from \eqref{eq:rate_P}, since $\sigma_{\min}(U_{0|2i})/\sqrt{j}\to\mu_\infty$. The right-hand
side of \eqref{eq:consistency} tends to zero as $i\to\infty$ by
Proposition~\ref{prop:rate}. \qed
\end{pf}

Consequently, the results of Section~\ref{subsec:finite} hold asymptotically for noisy data.

\begin{remark}[White inputs]\label{rmq:white}
The bound of Proposition~\ref{prop:rate} holds for any input and any number of samples. For a white input, i.e.\ a zero-mean quasi-stationary signal whose samples are uncorrelated, the bias due to initial conditions also vanishes when the number of samples grows, for any fixed $i$, as  
$$\mathbf{X}_0U_{0|2i}^{\dagger} = \big(\tfrac{1}{j}\mathbf{X}_0U_{0|2i}^T\big)
\big(\tfrac{1}{j}U_{0|2i}U_{0|2i}^T\big)^{-1}$$
and $\frac{1}{j}\mathbf{X}_0U_{0|2i}^T\to 0$.
\end{remark}

\begin{remark}[Order selection with noise]
\label{rmq:noise_rank}
For a finite number of samples, the noise term in \eqref{eq:noisy_projection} makes $\tilde{\mathcal{P}}^{v}_E$ generically full rank. Since $\sigma_{n+1}(Z)$ is the distance of a matrix $Z$ to the set of matrices of rank at most $n$ \citep{eckart1936approximation}, and $\tilde{\mathcal{P}}_E$ has rank $n$ by Theorem~\ref{thm:finite},
\begin{equation}\label{eq:noise_rank}
  \sigma_{n+1}(\tilde{\mathcal{P}}^{v}_E)\leq
  \|V_{i|2i}U_{0|2i}^{\dagger}\|_2\leq
  \frac{\|V_{i|2i}\|_2}{\sigma_{\min}(U_{0|2i})}.
\end{equation}
The order can thus only be read from a gap between $\sigma_n$ and $\sigma_{n+1}$. This gap is blurred when the noise level is high, when $j$ is small, when the system has weakly controllable or observable modes, i.e.\ a small $\sigma_n(\mathcal{P}_E)$, or when $U_{0|2i}$ is ill conditioned: the noise contribution is amplified by $1/\sigma_{\min}(U_{0|2i})$, which, for large $i$, is governed by the minimum of the input spectrum. This difficulty is shared with the Hankel and Loewner frameworks when applied to noisy data \citep{kergus2022}.
\end{remark}

\subsection{Summary and implementation}\label{subsec:algo}

The proposed approach builds a descriptor realization of
\eqref{eq:sys} directly from a single input--output trajectory, without estimating Markov parameters, frequency response samples or a state sequence. A single projection of the output data onto the input
data, $\tilde{\mathcal{P}} = Y_{i|2i}U_{0|2i}^{\dagger}$, provides
blocks that define the Petrov--Galerkin projection \eqref{eq:PG} of the
system with $\mathbf{V}=\tilde{\mathcal{R}}_i$ and
$\mathbf{W}^T=\mathcal{O}_i$, whose bases are never computed. As in the Hankel and Loewner frameworks, the order is revealed by the singular values of $\tilde{\mathcal{P}}_E$ (Theorem~\ref{thm:finite}), and a minimal realization or a reduced-order model is obtained by compression (\eqref{eq:svd_P_E} and \eqref{eq:dss_P_reduced}). The procedure is summarized in Algorithm~1.

\begin{center}
\fbox{\begin{minipage}{0.94\columnwidth}
\textbf{Algorithm 1.} Descriptor realization from an input--output trajectory.

\smallskip
\noindent\textit{Inputs:}
\begin{itemize}
    \item data $\{\mathbf{u}_k,\mathbf{y}_k\}_{k=0}^{2K-1}$;
    \item horizon $(2K-m)/(2m+2)\geq i\geq n$.
\end{itemize}
\smallskip
\begin{enumerate}
  \item Build $U_{0|2i}$ and $Y_{i|2i}$ with $j=2(K-i)$ columns, and
  check that $U_{0|2i}$ has full row rank.
  \item Compute $\tilde{\mathcal{P}} = Y_{i|2i}U_{0|2i}^{\dagger}$ and
  extract $\tilde{\mathcal{P}}_E$, $\tilde{\mathcal{P}}_A$,
  $\tilde{\mathcal{P}}_B$, $\tilde{\mathcal{P}}_C$ and
  $\tilde{\mathcal{P}}_D$ as in \eqref{eq:Pblocks_finite}.
  \item Compute the SVD $\tilde{\mathcal{P}}_E = X\Sigma Y^T$ and   select the order $r$ from the decay of its singular values: $r=n$ for a realization, $r<n$ for a reduced-order model.
  \item Build the model \eqref{eq:dss_P_reduced}.
  \item \textit{(Optional)} Re-estimate initial-state, input and feedthrough matrices by solving the linear least-squares problem \eqref{eq:LS}.
\end{enumerate}
\noindent\textit{Output:} model \eqref{eq:dss_P_reduced}
of order $r$.
\end{minipage}}
\end{center}

The \textit{\textbf{choice of $i$}} constitutes a bias--variance trade-off. For asymptotically stable systems, both sources of error fade as the amount of data increases, but through two different dimensions of the data matrices $U_{0|2i}$ and $Y_{i|2i}$. The initial-condition bias decreases exponentially with
the number $i$ of block rows (Proposition~\ref{prop:rate}), while the noise contribution decreases with the number $j$ of columns
(Proposition~\ref{prop:consistency}). For a given trajectory of $2K$ samples, increasing $i$ reduces the bias but leaves fewer columns to average the noise, and increases the number $(i+1)p\times(2i+1)m$ of entries
estimated in $\tilde{\mathcal{P}}$, hence the variance. 
Alternatively, the least-squares step \eqref{eq:LS}
removes the bias for any $i$.

For \textit{\textbf{systems that are not asymptotically stable}}, Theorem~\ref{thm:finite}, the compression \eqref{eq:dss_P_reduced}
and the least-squares step \eqref{eq:LS} still hold, so that, with noise-free data and under the rank conditions of Theorem~\ref{thm:finite}, the order and the poles are recovered, and the least-squares step yields an exact realization. On the contrary, the asymptotic results require stability. If $\mathbf{A}$ has
eigenvalues on or outside the unit circle, $\|\mathbf{A}^i\|_2$ does not decay, so that the bias cannot be reduced by increasing $i$ as suggested in Proposition \ref{prop:rate}. Corollary~\ref{cor:rank} no longer guarantees the rank condition of Theorem~\ref{thm:finite}: $i$ should then be kept small, and the least-squares step becomes necessary. Its regressors \eqref{eq:LS} may cause ill-conditioning over long horizons. Finally, the noise term $V_{i|2i}U_{0|2i}^{\dagger}$ still vanishes when the noise is uncorrelated with the input, but unstable systems are usually operated in closed loop, in which case this assumption is violated: closed-loop
identification is beyond the scope of this paper.


\subsection{Comparison with existing methods}\label{subsec:comparison}

\paragraph*{Hankel and Loewner frameworks:} The projection $\tilde{\mathcal{P}}$ is an estimate of the Hankel pencil, up to a reordering of its columns, obtained directly from an input--output trajectory. The difference with a two-step approach, in which the Markov parameters are first estimated, e.g.\ by a finite impulse response fit, and then arranged in $\mathcal{H}$, lies in the structure of the error. In the proposed approach, the finite-data
error $\mathcal{O}_{i+1}\mathbf{A}^i\mathbf{X}_0U_{0|2i}^{\dagger}$ preserves the rank-$n$ factorization (Theorem~\ref{thm:finite}), whereas truncation errors on estimated Markov parameters do not, which blurs the order selection even with noise-free data. The same holds for the Loewner framework, whose frequency-domain samples must be estimated from the time-domain data.

\paragraph*{Subspace identification:}
Equation \eqref{eq:IOequation_x0} coincides with the matrix input--output equation of subspace identification
\citep{vanoverschee1994}, in which $\Delta_iU_{0|i-1}+\mathbf{A}^i\mathbf{X}_0$ is the state sequence at time $i$. Subspace methods only retain the column space of the projection matrix to estimate $\mathcal{O}_i$, from which $\mathbf{A}$
and $\mathbf{C}$ are estimated using shift invariance, or reconstruct the state sequence, as in N4SID, which also uses past outputs. Here, both column and row spaces of the projection matrix are exploited: its column space gives the observable subspace, as in subspace methods, and its row space gives that of the reversed reachability matrix. The compression \eqref{eq:dss_P_reduced} is thus a two-sided  Petrov--Galerkin projection onto both subspaces,
as in the Hankel and Loewner frameworks, rather than a one-sided estimation of $\mathcal{O}_i$. No state sequence is estimated, and the descriptor realization, the order and the reduced-order models are read from a single pencil.

\section{Numerical examples}\label{sec:num}
To illustrate the proposed approach and to compare it to existing approaches, the following second-order system is considered:
\begin{equation}\label{eq:example}
  \mathbf{H}(z) = \frac{1}{(z-\rho e^{j\theta})(z-\rho e^{-j\theta})},
\end{equation}
with $\theta=0.6$~rad and the spectral radius $\rho\in\{0.8,\ 0.95\}$ is varied to bring the poles closer to the unit circle. 

Two persistently exciting inputs of unit variance and of length $2K=2000$ are used:
\begin{itemize}
  \item a \emph{white} input, i.e.\ a zero-mean white Gaussian noise to illustrate Remark \ref{rmq:white};
  \item a \emph{colored} input, obtained by filtering a white Gaussian noise $\mathbf{e}_k$ through
  $(1+0.9z^{-1})/(1-0.5z^{-1})$, to observe the bias on $\mathbf{B}$ and $\mathbf{D}$ vanish asymptotically when $i$ increases.
\end{itemize}
The initial state is $\mathbf{x}_0=0$, which still introduces a bias since $X_0$ is composed of the first $j$ state values in \eqref{eq:IOequation_x0}. 

The accuracy of a model $\hat{\mathbf{H}}$ is measured by the relative error on the frequency response,
\begin{equation}\label{eq:metric}
  e_{\mathbf{H}} = \bigg(\frac{\sum_{\ell}|\mathbf{H}(e^{j\omega_\ell})-\hat{\mathbf{H}}(e^{j\omega_\ell})|^2}
  {\sum_{\ell}|\mathbf{H}(e^{j\omega_\ell})|^2}\bigg)^{1/2},
\end{equation}
over $100$ frequencies $\omega_\ell$ evenly spaced in $[0,\pi]$. 

In each pencil method, the order $r$ is selected based on the singular values $\sigma_k$ of the corresponding pencil matrix, such that $\forall ~k>r, ~\sigma_k=0$.


The proposed approach (Algorithm~1), with and without the least-squares step \eqref{eq:LS}, is compared to:
\begin{itemize}
    \item N4SID, through the \texttt{n4sid} function of the MATLAB System Identification Toolbox with default options and the true order $n=2$;
    \item The Hankel framework, denoted FIR + Hankel, recalled in Section~\ref{subsec:HF}, where Markov parameters are estimated by a least-squares fit of a finite impulse response;
    \item The Loewner framework, denoted SPA + Loewner, recalled in Section~\ref{subsec:LF}, and applied to samples of the frequency response estimated by spectral analysis and split alternately between $\{\mu_i\}$ and $\{\lambda_j\}$. 
\end{itemize}

\subsection{Noise-free data}\label{subsec:num_noisefree}

\begin{figure}[h]
    \centering
    \includegraphics[width=.8\textwidth, trim=1.5cm 0.5cm 1.5cm 1cm, clip]{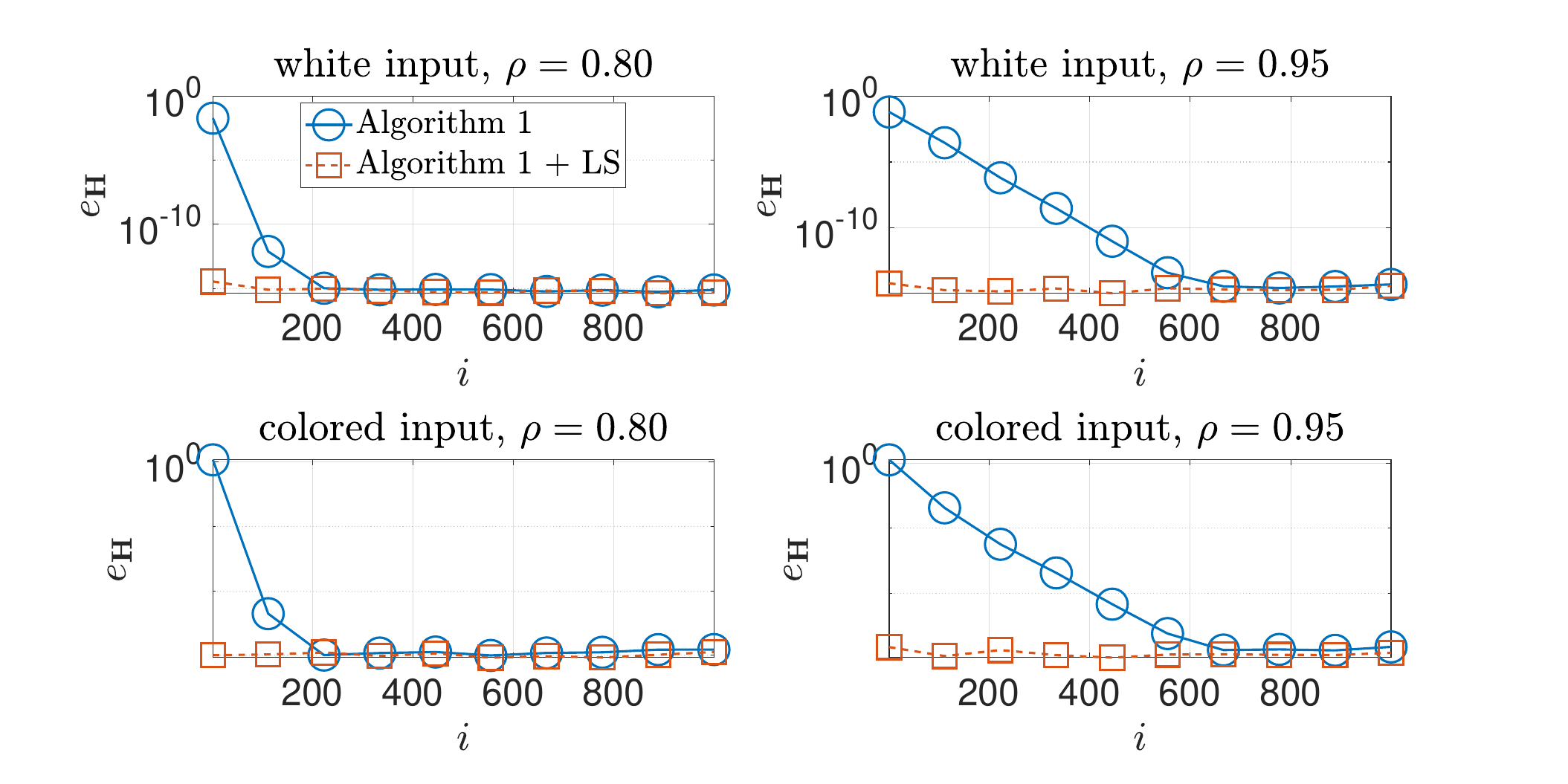}
    \caption{Relative error $e_{\mathbf{H}}$ \eqref{eq:metric} of the models obtained with Algorithm~1 in the noise-free case, with and without the least-squares step (LS), as a function of the horizon $i$.}
    \label{fig:noise_free_eH}
\end{figure}

Figure\ref{fig:noise_free_eH} shows the error of the models obtained with Algorithm~1 as a function of $i$. Without the least-squares step, the error decreases exponentially with $i$, as predicted by Proposition~\ref{prop:rate}, and more slowly when the poles are closer to the unit circle: for $i=112$, $e_{\mathbf{H}}\approx 10^{-12}$ for $\rho=0.8$, but only $e_{\mathbf{H}}\approx 3\cdot 10^{-4}$ for $\rho=0.95$, which is consistent with the decay rates $0.8^{112}\approx 10^{-11}$ and $0.95^{112}\approx 3\cdot 10^{-3}$. With the least-squares step \eqref{eq:LS}, the error reaches machine precision for all values of $i$ and both values of $\rho$: the bias is entirely removed, and $i$ no longer needs to be large.

\begin{figure}[h]
    \centering
    \includegraphics[width=.8\textwidth, trim=1.5cm 0.5cm 1.5cm 1cm, clip]{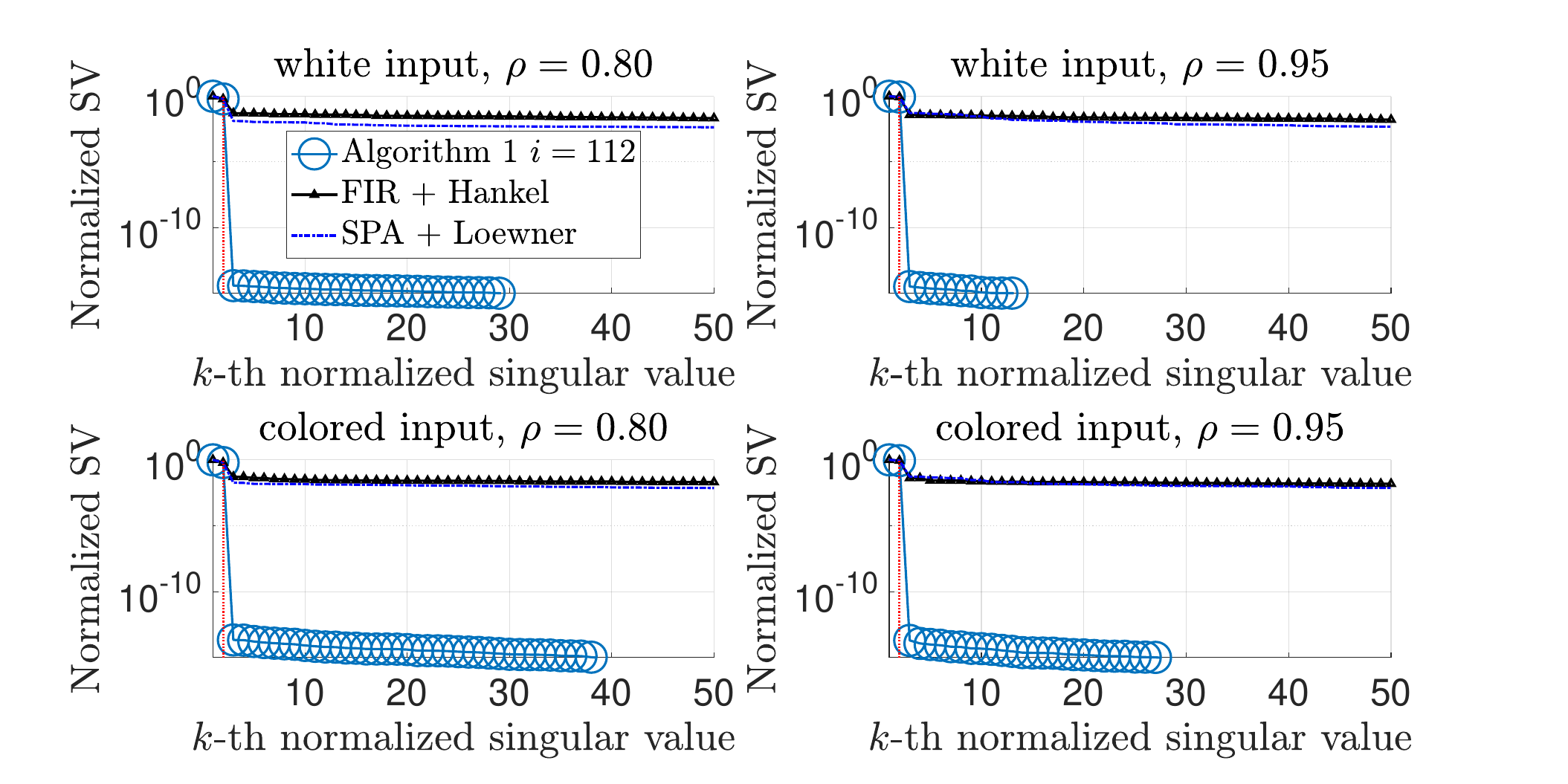}
    \caption{Normalized singular values of $\tilde{\mathcal{P}}_E$ for $i=112$ in the noise-free case, and of the Hankel and Loewner matrices built from the estimated Markov parameters and frequency response samples.}
    \label{fig:noise_free_svd}
\end{figure}

Fig.~\ref{fig:noise_free_svd} shows the normalized singular values of $\tilde{\mathcal{P}}_E$ for $i=112$. In all configurations, only two of them are nonzero up to machine precision, so that the order $n=2$ is revealed exactly, even for $\rho=0.95$, where the bias is not negligible. This illustrates Theorem~\ref{thm:finite}: the initial-condition bias preserves the rank of the pencil. On the contrary, the Hankel and Loewner matrices built from the estimated Markov parameters and frequency response samples have no gap in their singular values. The estimation errors of the intermediate non-parametric models destroy the low-rank structure, and the order cannot be read from these pencils, even with noise-free data.

Table~\ref{tab:polezero} reports the poles and zeros of the models obtained for $i=112$. The poles are recovered exactly: the largest error between the true and identified poles is $3.3\cdot 10^{-16}$ over the four configurations, as stated by Theorem~\ref{thm:finite}. The bias only affects the input and feedthrough matrices, and thus the zeros: the true system has two zeros at infinity, whereas the models obtained with Algorithm~1 have finite zeros, which get closer to the unit circle as the bias increases, e.g.\ $|z|\approx 48$ and $|z|\approx 32$ for $\rho=0.95$. After the least-squares step, these zeros are pushed to infinity.

\begin{table}[h]
\centering
{\footnotesize\setlength{\tabcolsep}{2pt}
\begin{tabular}{lc|cc|cc}
\hline
 & & \multicolumn{2}{c|}{Poles} & \multicolumn{2}{c}{Zeros (true: $2\times\infty$)} \\
Input & $\rho$ & True & Alg.~1 & Alg.~1 & Alg.~1+LS \\
\hline
white & 0.80 & $0.66 \pm 0.45j$ & $0.66 \pm 0.45j$ & -- & $\infty$ \\
white & 0.95 & $0.78 \pm 0.54j$ & $0.78 \pm 0.54j$ & $0.79 \pm 47.65j$ & $\infty$ \\
colored & 0.80 & $0.66 \pm 0.45j$ & $0.66 \pm 0.45j$ & $0.82 \pm 553553.69j$ & $\infty$ \\
colored & 0.95 & $0.78 \pm 0.54j$ & $0.78 \pm 0.54j$ & $0.81 \pm 31.95j$ & $\infty$ \\
\hline
\end{tabular}}
\caption{Poles and zeros of the models identified from noise-free data for
$i=112$. The true system has two zeros at infinity. }
\label{tab:polezero}
\end{table}

Table~\ref{tab:noise_free_comparison} summarizes the accuracy of all methods. The input spectrum has little influence on the results. Algorithm~1 with the least-squares step and N4SID both reach machine precision in all configurations, which is expected since both methods are exact for noise-free data. Without the least-squares step, Algorithm~1 reaches the same accuracy for $\rho=0.8$ when $i$ is large enough, whereas for $\rho=0.95$ the bias decays too slowly for the horizons allowed by the data length, and the least-squares step is needed. Finally, the two-step pencil methods are limited to $e_{\mathbf{H}}\approx 10^{-2}$ by the estimation of the Markov parameters or of the frequency response, and, since their pencils are numerically full rank, they lead to models of very high order.

\begin{table}[h]
\centering
{\footnotesize\setlength{\tabcolsep}{2pt}
\begin{tabular}{l|cc|cc}
\hline
 & \multicolumn{2}{c|}{White input} & \multicolumn{2}{c}{Colored input} \\
Method & $\rho=0.80$ & $\rho=0.95$ & $\rho=0.80$ & $\rho=0.95$ \\
\hline
Alg.~1, $i=112$ & $-12.1$\,(2) & $-3.5$\,(2) & $-11.8$\,(2) & $-3.4$\,(2) \\
Alg.~1, $i=334$ & $-15.1$\,(2) & $-8.5$\,(2) & $-14.8$\,(2) & $-8.4$\,(2) \\
Alg.~1+LS, $i=112$ & $-15.1$\,(2) & $-14.7$\,(2) & $-15.1$\,(2) & $-15.1$\,(2) \\
Alg.~1+LS, $i=334$ & $-15.2$\,(2) & $-14.6$\,(2) & $-15.1$\,(2) & $-14.7$\,(2) \\
\hline
FIR + Hankel & $-1.7$\,(1000) & $-1.6$\,(1000) & $-1.7$\,(1000) & $-1.8$\,(1000) \\
SPA + Loewner & $-2.2$\,(1774) & $-1.7$\,(1774) & $-2.0$\,(1774) & $-1.7$\,(1774) \\
N4SID$^\ast$ & $-14.8$\,(2) & $-14.1$\,(2) & $-14.8$\,(2) & $-14.1$\,(2) \\
\hline
\end{tabular}}
\caption{Comparison of the different methods in the noise free case through $\log_{10}e_{\mathbf{H}}$ and selected order (in brackets) of the identified models. $^\ast$Order fixed to $n=2$.}
\label{tab:noise_free_comparison}
\end{table}

\subsection{Noisy data}\label{subsec:num_noisy}
 
\begin{figure}[t]
    \centering
    \includegraphics[width=.8\textwidth, trim=1.5cm 0.5cm 1.5cm 1cm, clip]{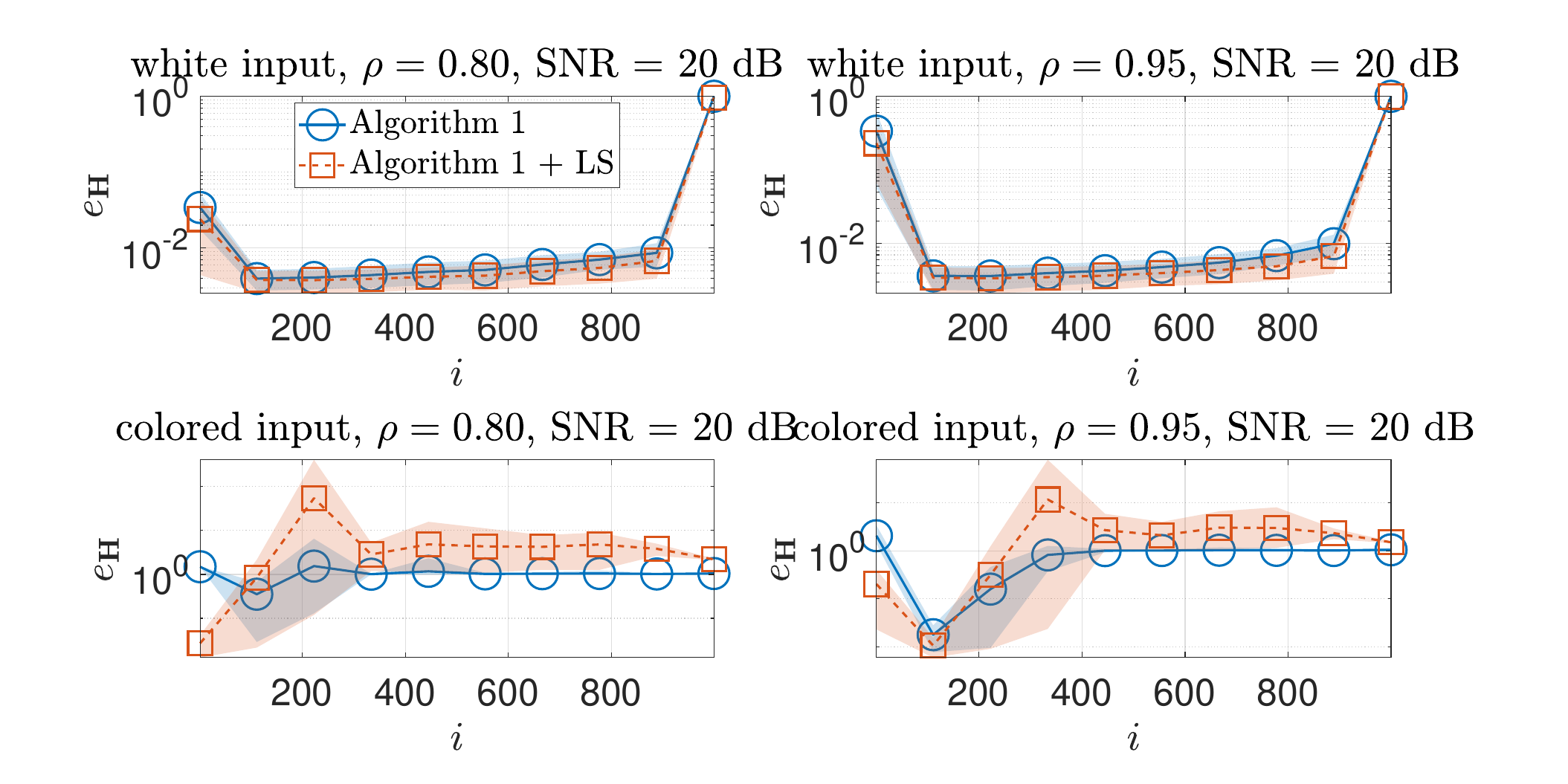}
    \caption{Noisy data, $\mathrm{SNR}=20$~dB: mean of $e_{\mathbf{H}}$ over $50$ noise realizations (lines) and mean $\pm$ one standard deviation (shaded), for Algorithm~1 with and without the least-squares step (LS), as a function of the horizon $i$.}
    \label{fig:noisy_eH}
\end{figure}

The outputs are now corrupted by an additive zero-mean white Gaussian noise, with $\mathrm{SNR}=10\log_{10}(\mathrm{var}(\mathbf{y})/\mathrm{var}(\mathbf{v}))=20$~dB. For each configuration, the same input realization and the zero initial state of Section~\ref{subsec:num_noisefree} are used with $50$ independent noise realizations, and the order is fixed to $n=2$ for all methods. Fig.~\ref{fig:noisy_eH} and Table~\ref{tab:noisy_comparison} report the mean and standard deviation of the errors over the realizations.
 
With the white input, the error of Algorithm~1 is dominated by the initial-condition bias only for the smallest horizon, $i=2$, where the least-squares step reduces it. For $i\geq 112$, the bias is negligible with respect to the noise contribution, so that the least-squares step brings little improvement, and the error slowly increases with $i$: a larger $i$ leaves fewer columns $j$ to average the noise and increases the number of entries of $\tilde{\mathcal{P}}$ to estimate (Section~\ref{subsec:algo}). For the largest horizon, $j$ is close to $(2i+1)m$, the projection nearly interpolates the noisy outputs. The best accuracy is thus obtained for moderate horizons, here $i\approx 112$, which illustrates the bias--variance trade-off of Section~\ref{subsec:algo}.
 
\begin{figure}[t]
    \centering
    \includegraphics[width=.8\textwidth, trim=1.5cm 0.5cm 1.5cm 1cm, clip]{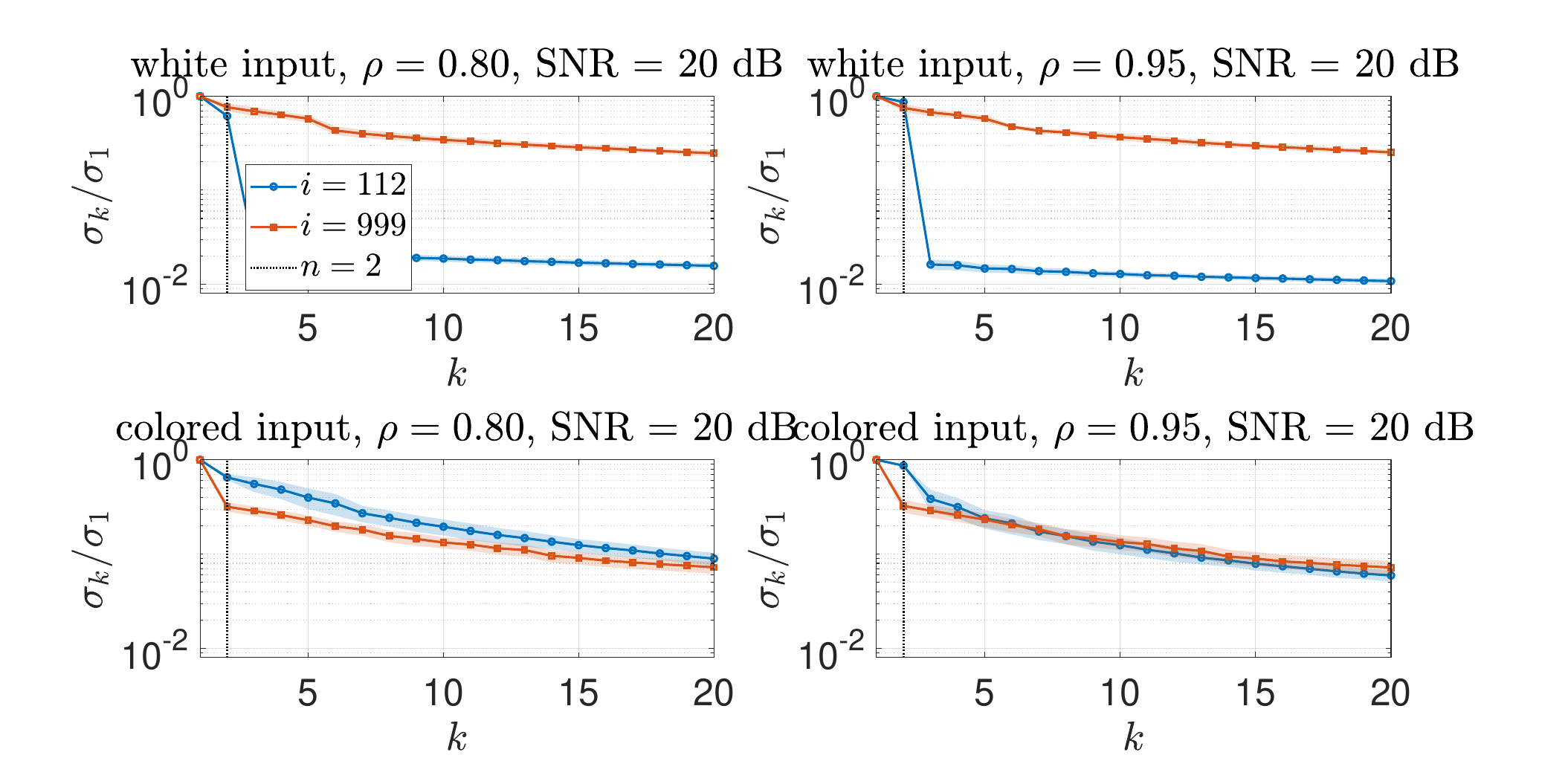}
    \caption{Noisy data, $\mathrm{SNR}=20$~dB: mean normalized singular values of $\tilde{\mathcal{P}}^{v}_E$ over $50$ noise realizations (lines) and mean $\pm$ one standard deviation (shaded), for $i=112$ and $i=999$.}
    \label{fig:noisy_svd}
\end{figure}

Fig.~\ref{fig:noisy_svd} shows the singular values of $\tilde{\mathcal{P}}^{v}_E$. With the white input and $i=112$, the noise makes the matrix full rank, so that a numerical-rank threshold no longer applies, but a clear gap remains after $\sigma_2$, with $\sigma_3/\sigma_1\approx 10^{-2}$: the order $n=2$ is still revealed by the largest ratio $\sigma_k/\sigma_{k+1}$. This gap vanishes for the largest horizon, where the noise contribution in \eqref{eq:noise_rank} is no longer averaged, and is never visible with the colored input.
 
The colored input degrades Algorithm~1 much more than N4SID: for $i=112$, $\log_{10}e_{\mathbf{H}}=-0.7\pm 0.6$ and $-1.8\pm0.2$ for $\rho=0.8$ and $\rho=0.95$, against $-2.3\pm0.2$ and $-2.1\pm0.3$ for N4SID. As shown by \eqref{eq:noise_rank}, the noise term $V_{i|2i}U_{0|2i}^{\dagger}$ is amplified by $1/\sigma_{\min}(U_{0|2i})$, which, for large $i$, is governed by the minimum of the input spectrum. The filter $(1+0.9z^{-1})/(1-0.5z^{-1})$ has a zero close to $z=-1$: once normalized to unit variance, its spectrum is about $10^{-3}$ at $\omega=\pi$, so that the noise contribution is amplified about $30$ times more than with the white input. N4SID, which also uses past outputs and weights the projection, is less sensitive to this ill-conditioning. 
 
With the white input, Algorithm~1 with $i=112$ reaches the accuracy of N4SID for $\rho=0.8$, with $\log_{10}e_{\mathbf{H}}=-2.4$ for both methods, and improves on it for $\rho=0.95$, with $-2.5\pm0.2$ against $-2.0\pm0.2$, i.e.\ an error about three times smaller. 
 
\begin{table}[h]
\centering
\caption{Noisy data, $\mathrm{SNR}=20$~dB: mean $\pm$ standard deviation of $\log_{10}e_{\mathbf{H}}$ over $50$ noise realizations. The order is fixed to $n=2$ for all methods.}
\label{tab:noisy_comparison}
{\footnotesize\setlength{\tabcolsep}{1.5pt}
\begin{tabular}{l|cc|cc}
\hline
 & \multicolumn{2}{c|}{White input} & \multicolumn{2}{c}{Colored input} \\
Method & $\rho=0.80$ & $\rho=0.95$ & $\rho=0.80$ & $\rho=0.95$ \\
\hline
Alg.~1, $i{=}112$ & $-2.4{\pm}0.1$ & $-2.5{\pm}0.2$ & $-0.7{\pm}0.6$ & $-1.8{\pm}0.2$ \\
Alg.~1, $i{=}999$ & $0.0{\pm}0.0$ & $0.0{\pm}0.0$ & $0.0{\pm}0.0$ & $0.0{\pm}0.0$ \\
Alg.~1+LS, $i{=}112$ & $-2.4{\pm}0.2$ & $-2.5{\pm}0.2$ & $-0.6{\pm}0.8$ & $-2.0{\pm}0.2$ \\
Alg.~1+LS, $i{=}999$ & $0.0{\pm}0.0$ & $0.0{\pm}0.0$ & $0.3{\pm}0.0$ & $0.2{\pm}0.0$ \\
\hline
FIR + Hankel & $0.2{\pm}0.4$ & $-0.4{\pm}0.6$ & $0.6{\pm}0.7$ & $0.4{\pm}0.4$ \\
SPA + Loewner & $-1.4{\pm}0.0$ & $-1.3{\pm}0.0$ & $-0.4{\pm}0.1$ & $-0.4{\pm}0.1$ \\
N4SID & $-2.4{\pm}0.2$ & $-2.0{\pm}0.2$ & $-2.3{\pm}0.2$ & $-2.1{\pm}0.3$ \\
\hline
\end{tabular}}
\end{table}

\subsection{High-order benchmark and obtention of reduced-order model}\label{subsec:num_hospital}

To demonstrate the ability of the proposed approach to obtain a reduced order model, the Los Angeles hospital model from COMPleib \citep{leibfritz2004compleib} is considered. It is a SISO building model of order $n=48$, discretized with the Tustin method and $T_s=15$~ms. It is identified from $2K=1000$ noise-free samples obtained with a white input, and compared to N4SID with default options. The error $e_{\mathbf{H}}$ is computed as in \eqref{eq:metric}, over $1000$ frequencies to resolve the resonances.

This model include $24$ flexible modes that are lightly damped: after discretization, the poles lie very close to the unit circle, with $\max|\lambda|=\textbf{[TBD]}$. The initial-condition bias then decays slowly with $i$ (Proposition~\ref{prop:rate}), and any small error on the poles may move them outside the unit circle. Second, the record is short with respect to the order, so that $i\leq 249$. Third, the Hankel singular values decay slowly, so that reduced-order models are needed, but the choice of the retained directions matters. N4SID does not enforce stability: $\mathbf{A}$ is obtained by least squares from an estimated state sequence, whose dominant directions are computed from a weighted oblique projection onto past inputs and outputs. With noise-free data, the past outputs are linear combinations of the states and of the past inputs, so that this projection involves nearly rank-deficient matrices, and its errors, combined with the truncation to $r$ states, are enough to push lightly damped poles outside the unit circle. On the contrary, for $r=n$, Theorem~\ref{thm:finite} guarantees that the poles of Algorithm~1 are those of the system, whatever the bias, and for $r<n$ the model is a Petrov--Galerkin projection of the system onto its dominant observable and reachable directions.

\begin{figure}[t]
    \centering
    \includegraphics[width=.7\textwidth, trim=1.5cm 0.5cm 1.5cm 1cm,clip]{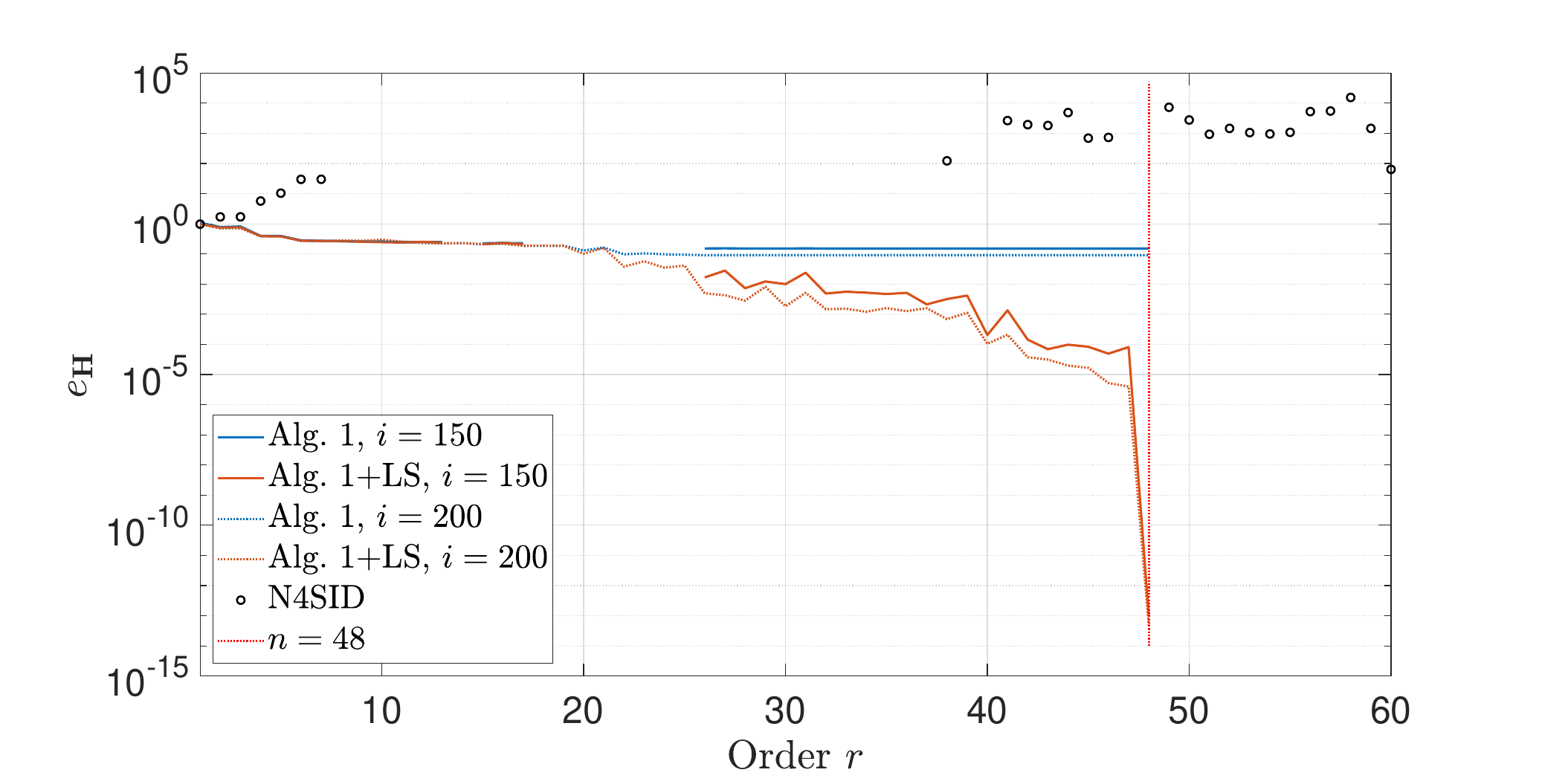}
    \caption{Los Angeles hospital, noise-free data: $e_{\mathbf{H}}$ as a function of the order $r$ of the identified model. Only stable models are shown.}
    \label{fig:hospital_order}
\end{figure}

Fig.~\ref{fig:hospital_order} shows $e_{\mathbf{H}}$ as a function of the order $r$, for $i=150$ and $i=200$, and Table~\ref{tab:hospital} reports it for $r=5$ and for the order $r_{\mathrm{det}}$ detected from the singular values of $\tilde{\mathcal{P}}_E$. 

\begin{table}[h]
\centering
\caption{Los Angeles hospital, noise-free data: $\log_{10}e_{\mathbf{H}}$ for a reduced order $r=10$ and for the detected order $r_{\mathrm{det}}$ (in brackets).}
\label{tab:hospital}
{\footnotesize\setlength{\tabcolsep}{3pt}
\begin{tabular}{l|cc}
\hline
Method & $r=5$ & $r=r_{\mathrm{det}}$ \\
\hline
Alg.~1, $i=150$ & $-0.4$ & $-0.8$\,(48) \\
Alg.~1, $i=200$ & $-0.4$ & $-1.0$\,(48) \\
Alg.~1+LS, $i=150$ & $-0.4$ & $-13.0$\,(48) \\
Alg.~1+LS, $i=200$ & $-0.4$ & $-13.3$\,(48) \\
N4SID & $1.0$ & unstable\,(48) \\
\hline
\end{tabular}}
\end{table}

\section{Conclusion and outlooks}\label{sec:conclu}
 This paper has proposed a matrix pencil built directly from a single input--output trajectory, by projecting output block Hankel matrices onto input block Hankel matrices. Its blocks define a descriptor realization that is a two-sided Petrov--Galerkin projection of the system, from which minimal realizations and reduced-order models are obtained by compression, as in the Hankel and Loewner frameworks, but without estimating Markov parameters or frequency response samples. With finite data, the initial conditions bias the pencil without destroying its factorization: the order and the poles are recovered exactly from noise-free data, the bias only affects the zeros, decays exponentially with the horizon and can be removed by least squares, and the estimates are consistent under output noise uncorrelated with the input. The numerical examples confirm these properties: the proposed approach reveals the order where the two-step pencil methods cannot, and is competitive with N4SID with a white input\textbf{[TBD: , and provides stable reduced-order models of a lightly damped high-order benchmark]}, but it is more sensitive to ill-conditioned inputs in the presence of noise.
 
Future work will address the noisy case, by weighting the projection to reduce its sensitivity to the input spectrum and by improving the order selection when the singular value gap is blurred. The approach could also be extended to nonlinear systems described by Volterra series: since their output is linear in the Volterra kernels, a projection onto data matrices built from products of past inputs could provide generalized Hankel pencils, as those used for bilinear systems \citep{isidori1973direct,antoulas2016bilinear}, directly from time-domain trajectories.

\bibliography{ifacconf}  

\end{document}